\documentclass[11pt]{article}
\usepackage[margin=1in]{geometry}
\usepackage[colorlinks=true,citecolor=blue]{hyperref}
\usepackage{microtype}
\usepackage{amsmath,amssymb,amsthm}
\usepackage{enumitem,url}
\newcommand{\supt}{^\top} % BvS I think this looks better: thinner, higher
\newcommand{\one}{\mathbf 1}

\newtheorem{theorem}{Theorem}

\newtheorem{remark}{Remark}
\usepackage{etoolbox}
\AtBeginEnvironment{itemize}{\setlength{\parskip}{0pt}}
\AtBeginEnvironment{enumerate}{\setlength{\parskip}{0pt}}
\usepackage{titlesec}
\titlespacing*{\section}{0pt}{3.5ex plus 1ex minus .2ex}{.5ex}
\titlespacing*{\subsection}{0pt}{2ex plus .5ex minus .2ex}{0pt}
\begin{document}

%\title{A Note on the Equivalence of Linear Programming and Zero-Sum Games}
% "A Note on" says nothing
\title{Simplified Equivalence of Linear Programming and Zero-Sum Games}

\author{%
  Ilan Adler\\
  {\small Department of IEOR}\\
  {\small University of California, Berkeley}\\
  {\small\texttt{ilan@berkeley.edu}}
  \and
  Bernhard von Stengel\\
  {\small Department of Mathematics}\\
  {\small London School of Economics}\\
  {\small\texttt{b.von-stengel@lse.ac.uk}}
}  

\date{November 30, 2026}
\maketitle

\begin{abstract}
We give short proofs of the Brooks--Reny and von Stengel reductions
of linear programming to zero-sum games by relating the players'
equilibrium LPs to bounded Phase I problems for the Dantzig system, whose linear inequalities characterize primal–dual optimality. We also give a
single-game reduction that adds one row to Dantzig's matrix. The game
retains value zero, and every column equilibrium strategy yields either an
optimal primal--dual pair or a Farkas certificate. 
When the Dantzig system is feasible, the three games' column equilibrium
strategies are in bijection. When it is infeasible, the Brooks--Reny and von
Stengel row equilibrium strategies correspond to a face of the new game's
column-equilibrium polytope.

For rational data all three games admit a direct construction with an
a priori bound, and recovery requires only selection and rescaling of
equilibrium coordinates. For arbitrary real data we give a Cook
reduction based on Adler's variable elimination observation, using Dantzig's original game without a bound. Each
unresolved stage eliminates complementary pairs, and a resolution
of the smaller LP pair lifts to the original one. The reduction uses
at most $m+n$ game calls for $m$ constraints and $n$ variables and
works over any ordered field.
\end{abstract}

\section{Introduction}\label{sec:introduction}

Solving a finite two-person zero-sum game can be formulated as a linear program.
The converse direction, reducing a linear-programming problem to a
zero-sum game, is more subtle. We say that a primal--dual LP pair is
\emph{resolved} when we obtain either optimal solutions of both programs
or a certificate that at least one is infeasible. This terminology is
made precise in Section~2.

Dantzig \cite{Dantzig1951} reduced a primal--dual LP pair to a
skew-symmetric zero-sum game, necessarily of value zero. He also
identified a degenerate case in which an equilibrium fails to resolve
the pair. Adler \cite{Adler2013} excluded this case in a single-game
reduction by imposing a sufficiently large bound derived from estimates
on basic solutions. Adler also gave a Cook reduction that requires no
additional bounding constraint. When a game call leaves the problem
unresolved, the equilibrium supplies a direction that permits variables
to be eliminated, and the next game is formed from the smaller problem.

Brooks and Reny \cite{BrooksReny2023} and von Stengel \cite{vonStengel2024}
subsequently introduced single-game reductions that also produce
Farkas-type infeasibility certificates. As Brooks and Reny observed,
the infeasibility certificate obtained in Adler \cite{Adler2013},
although valid, does not generally identify which member of the
original primal--dual pair is infeasible. A Farkas-type certificate
supplies the additional information needed for that identification.
Both later constructions retain the zero-sum formulation and depart
from Dantzig's skew-symmetric construction. Their games have
nonnegative value. At zero value, any equilibrium column strategy
yields optimal solutions of both programs. At positive value, any
equilibrium row strategy provides a Farkas-type certificate identifying
an infeasible member of the pair.

We begin by giving shorter proofs of the Brooks--Reny and von Stengel
reductions. Our approach is to relate the players' equilibrium LPs to
a bounded Phase~I problem for the Dantzig system and its dual. At zero
value, we follow the direct arguments in the original papers. At
positive value, complementary slackness gives a short proof that every
equilibrium row strategy yields a Farkas certificate. The same Phase~I
formulations lead to the equilibrium bijections in Section~6.

In Section~3 we show that the Brooks--Reny column and row LPs are
equivalent to the standard Phase~I problem for the Dantzig system,
with the additional bound $\one\supt z\le M$, and its dual.
Von Stengel's construction adds a row to Dantzig's original game.
In the corresponding Phase~I problem, the bound becomes
$\one\supt z\le M+w$, where $w$ is the Phase~I variable. Section~4
shows how this modification leads to a short proof for the von
Stengel game.

Section~5 returns to Dantzig's original game. The probability of its
last column and the slack in its last row are complementary. In Dantzig’s game, both quantities can vanish.
We add one row
requiring their sum to be at least $1/(M+1)$. The resulting game
retains value zero, and exactly one of the two quantities is positive
at every column equilibrium strategy. If the probability is positive, the
column strategy yields an optimal primal--dual pair. If the slack is
positive, the same strategy yields a Farkas certificate. Thus either
outcome can be recovered from the column player alone. The construction
also extends to all complementary pairs (Remark~\ref{rem:complete-sc}).

Section~6 identifies the equilibrium sets that correspond under these
reductions. When the Dantzig system is feasible, the Brooks--Reny and
von Stengel column equilibrium strategies represent the same Phase~I optima, and
the von Stengel game and the new zero-value game have identical column
equilibrium strategies. When the system is infeasible, the Brooks--Reny and von
Stengel row equilibrium strategies represent the same Phase~I dual optima. These
correspond to a face of the new game's column-equilibrium polytope,
and an example shows that this face can be proper.

The recent claim of a strongly polynomial algorithm for linear
programming \cite{OpenAI2026} motivates the question in
Section~\ref{sec:framework} of what a reduction may compute outside
the game oracle. For rational data, we require game construction and
recovery to be in NC. Unless $\mathrm{NC}=\mathrm{P}$, these
computations alone cannot solve general rational LP.
Section~\ref{sec:direct} shows that von Stengel's explicit bound $M$
suffices for all three single-game reductions. It can be computed
from the dimensions and the input numerators and denominators.
We also discuss the corresponding bounds for algebraic data.

For arbitrary real data, we know of no strongly polynomial procedure
for obtaining such a bound a priori without first resolving the LP pair.
Section~\ref{sec:cook} gives a simplified version of Adler's Cook
reduction that uses Dantzig's original game and requires no $M$.
Each equilibrium either resolves the current primal--dual pair or
identifies complementary pairs that can be eliminated together.
The reduction applies over any ordered field and uses at most $m+n$
game calls. The total number of additional field operations and order
comparisons, including those needed to recover optimal solutions or
an infeasibility certificate for the original pair, is bounded by a
polynomial in $m$ and $n$.

\section{Preliminaries}\label{sec:preliminaries}

\subsection{Linear programming}

Let \(A\in\mathbb R^{m\times n}\), \(b\in\mathbb R^m\), and
\(c\in\mathbb R^n\). The primal--dual pair is
\[
(P)\qquad
\max\ c\supt x
\quad\text{subject to}\quad
Ax\le b,\qquad x\ge0,
\]
and
\[
(D)\qquad
\min\ b\supt y
\quad\text{subject to}\quad
A\supt y\ge c,\qquad y\ge0.
\]
We say that the LP pair is \emph{resolved} if either optimal solutions of
both \((P)\) and \((D)\) are produced, or a certificate is produced showing
that at least one of the two programs is infeasible.

The block notation is
\[
C=\begin{pmatrix}0&A\\-A\supt&0\end{pmatrix},\qquad
d=\binom b{-c},\qquad z=\binom yx.
\]
The \emph{Dantzig system} asks for a vector $z$ satisfying
\begin{equation}
Cz\le d,\qquad d\supt z\le0,\qquad z\ge0.
\label{eq:dantzig}
\end{equation}

A vector \(q\) satisfying
\begin{equation}
q\ge0,\qquad C\supt q\ge0,\qquad d\supt q<0
\label{eq:dantzig-farkas}
\end{equation}
certifies infeasibility of the Dantzig system, since any feasible \(z\)
would give
\[
0\le z\supt C\supt q=q\supt Cz\le q\supt d<0.
\]
In the rest of the note we refer to such a vector simply as a
\emph{Farkas certificate}.

\begin{theorem}\label{thm:dantzig-resolution}
The LP pair is resolved by the following alternatives.
\begin{enumerate}[label=(\roman*)]
\item If \(z=(y,x)\) solves the Dantzig system \eqref{eq:dantzig}, then
\[
Ax\le b,\qquad A\supt y\ge c,\qquad x,y\ge0,
\]
and
\[
d\supt z=b\supt y-c\supt x=0.
\]
Hence \(x\) and \(y\) are optimal solutions of \((P)\) and \((D)\).

\item
If \(q=(q_y,q_x)\) is a Farkas certificate \eqref{eq:dantzig-farkas},
then \(q_y,q_x\ge0\), \(A\supt q_y\ge0\), and \(Aq_x\le0\).
Since \(b\supt q_y-c\supt q_x=d\supt q<0\), at least one of the following holds:
\[
\begin{aligned}
 b\supt q_y<0 &\quad\text{and therefore }q_y\text{ certifies infeasibility of }(P),\\
 c\supt q_x>0 &\quad\text{and therefore }q_x\text{ certifies infeasibility of }(D).
\end{aligned}
\]
Both inequalities may hold.
\end{enumerate}
\end{theorem}

The standard Phase~I problem for \eqref{eq:dantzig} minimizes a common
relaxation $w$ of the inequalities $Cz\le d$ and $d\supt z\le0$.
The program $P_M$ in Section~3 adds the bounding constraint $\one\supt z\le M$.

\subsection{Zero-sum games}

Let \(B\in\mathbb R^{r\times s}\) be the payoff matrix of a zero-sum
game between a row player and a column player. If the row player chooses
row \(i\) and the column player chooses column \(j\), the column player
pays the row player \(B_{ij}\). The row player assigns probabilities to
the rows to maximize the expected payment, while the column player assigns
probabilities to the columns to minimize it.

Thus the row player chooses \(q\ge0,\ \one\supt q=1\), and the column player
chooses \(p\ge0,\ \one\supt p=1\). The expected payment from the column
player to the row player is \(q\supt Bp\).

A column strategy $p$ guarantees an upper bound $\delta$ precisely when
$Bp\le\delta\one$. A row strategy $q$ guarantees a lower bound $\delta$
precisely when $B\supt q\ge\delta\one$. The column LP minimizes its
upper bound and the row LP maximizes its lower bound. By minimax their
common optimum is the game value $v$, and their optimal strategies are
the column and row equilibrium strategies. For any optimal column strategy $p^*$ and optimal row strategy $q^*$,
complementary slackness gives
\[
q_i^*\bigl(v-(Bp^*)_i\bigr)=0,\qquad
p_j^*\bigl((B\supt q^*)_j-v\bigr)=0
\quad\text{for all }i,j.
\]

\section{The Brooks--Reny game}

For a positive scalar $M$, Brooks and Reny \cite{BrooksReny2023} 
use the zero-sum game with payoff matrix
\[
E_M=
\begin{pmatrix}
MC-d\one\supt&-d\\
Md\supt&0
\end{pmatrix}.
\]
The column and row LPs of $E_M$ transform into the bounded Phase~I
problem $P_M$ and its dual $D_M$, respectively:
\[
\begin{alignedat}{2}
(P_M)\quad &\min && w\\
&\text{s.t.}\quad && Cz-\one w\le d,\\
&&& d\supt z\le w,\\
&&& \one\supt z\le M,\\
&&& z\ge0,\quad w\in\mathbb R.
\end{alignedat}
\qquad
\begin{alignedat}{2}
(D_M)\quad &\max && -d\supt u-M\rho\\
&\text{s.t.}\quad && C\supt u+d\lambda+\one\rho\ge0,\\
&&& \one\supt u+\lambda=1,\\
&&& u,\lambda,\rho\ge0.\\
&&& \vphantom{w\in\mathbb R}
\end{alignedat}
\]

Let $w^*$ be the optimal value of $P_M$.

\noindent\textbf{Assumption on \(M\).}
The bound $M$ in Sections~3 and~4 is chosen so that $P_M$ has an optimum $(\bar z,w^*)$ with
\begin{equation}\label{eq:strict-M}
\one\supt\bar z<M.
\end{equation}
Section~\ref{sec:direct} gives an a priori choice of $M$ for rational data.

\begin{theorem}\label{thm:BR}
Under \eqref{eq:strict-M}, the Brooks--Reny game $E_M$ has value $w^*$
and resolves the LP pair as follows.
\begin{enumerate}[label=(\roman*)]
\item The game value satisfies $w^*\ge0$.
\item $w^*=0$ if and only if the Dantzig system \eqref{eq:dantzig}
is feasible. Every column equilibrium strategy
$(h^*,\sigma^*)$ at zero value
yields a solution $z^*=Mh^*$ of that system and hence an optimal
primal--dual pair.
\item $w^*>0$ if and only if the Dantzig system is infeasible.
In this case, every row equilibrium strategy
$(u^*,\lambda^*)$ corresponds
to a dual optimum $(u^*,\lambda^*,\rho^*)$ satisfying
\begin{equation}\label{eq:DM-positive}
\lambda^*=\rho^*=0,\quad u^*\ge0,\quad \one\supt u^*=1,\quad
C\supt u^*\ge0,\quad d\supt u^*=-w^*<0.
\end{equation}
Thus $u^*$ is a Farkas certificate.
\end{enumerate}
\end{theorem}
\begin{proof}
For a column strategy $(h,\sigma)$, normalization reduces its payoff
bounds to $MCh-d\le\delta\one$ and $Md\supt h\le\delta$.
With $(z,w)=(Mh,\delta)$ these are the first two constraints of
$P_M$, and $\sigma=1-\one\supt z/M$ gives the inverse.

For a row strategy $(u,\lambda)$, the first $m+n$ payoff bounds are
$M(C\supt u+d\lambda)\ge(\delta+d\supt u)\one$ and the last is
$-d\supt u\ge\delta$. Writing $M\rho=-d\supt u-\delta$ gives
exactly $D_M$, with inverse $\delta=-d\supt u-M\rho$.
Both substitutions preserve objectives. Minimax therefore gives
the common value $w^*$ and the bijections between the players'
equilibrium strategies and the respective Phase-I optima.

\medskip
\noindent\textit{(i)}
For any feasible point, even with the size constraint omitted,
skew-symmetry gives
\begin{equation}\label{eq:w-nonnegative}
-w\one\supt z\le d\supt z\le w,
\qquad\text{so}\qquad w\ge0.
\end{equation}

\medskip
\noindent\textit{(ii)}
Omitting the size constraint preserves the minimum $w^*$:
a feasible point with smaller $w$ could be mixed in a sufficiently
small proportion with $(\bar z,w^*)$ to improve $P_M$.
In the problem with that constraint omitted, $w=0$ is feasible
exactly when the Dantzig system is feasible. Thus $w^*=0$ exactly
in that case. The column substitution at zero value gives
$z^*=Mh^*$, which solves the Dantzig system.

\medskip
\noindent\textit{(iii)}
The equivalence follows from (ii) and $w^*\ge0$. Since the size constraint
has strict slack at $(\bar z,w^*)$, complementary slackness gives
$\rho^*=0$. The dual objective gives $d\supt u^*=-w^*<0$.
Multiplying $C\supt u^*+d\lambda^*\ge0$ by $(u^*)\supt$ gives
$0\le\lambda^*d\supt u^*$ by skew-symmetry, so $\lambda^*=0$.
The remaining dual constraints give \eqref{eq:DM-positive}.
\end{proof}

\section{The von Stengel game}

The game of von Stengel \cite{vonStengel2024} has payoff matrix
\begin{equation}\label{eq:FM}
F_M=\begin{pmatrix}C&-d\\d\supt&0\\\one\supt&-M\end{pmatrix},
\end{equation}
and value $v^*$. Column and row strategies are denoted by
$(p,t)$ and $(q,r,s)$, respectively.
At zero value the column LP gives the modified Phase~I primal
$\widetilde P_M$ at $w=0$. At positive value the row LP transforms
into its dual $\widetilde D_M$. Here the common relaxation $w$ also
applies to the bounding constraint:
\[
\begin{alignedat}{2}
(\widetilde P_M)\quad &\min && w\\
&\text{s.t.}\quad && Cz-\one w\le d,\\
&&& d\supt z\le w,\\
&&& \one\supt z-w\le M,\\
&&& z\ge0,\quad w\in\mathbb R.
\end{alignedat}
\qquad
\begin{alignedat}{2}
(\widetilde D_M)\quad &\max && -d\supt u-M\rho\\
&\text{s.t.}\quad && C\supt u+d\lambda+\one\rho\ge0,\\
&&& \one\supt u+\lambda+\rho=1,\\
&&& u,\lambda,\rho\ge0.\\
&&& \vphantom{w\in\mathbb R}
\end{alignedat}
\]

\begin{theorem}\label{thm:vScorrect}
Under \eqref{eq:strict-M}, the von Stengel game $F_M$ resolves the LP pair as follows.
\begin{enumerate}[label=(\roman*)]
\item The game value satisfies $v^*\ge0$.
\item $v^*=0$ if and only if the Dantzig system is feasible.
At zero value, the column equilibrium strategies $(p,t)$ correspond bijectively
to the optima $(z,0)$ of $P_M$ by $z=p/t$. Thus every column
equilibrium strategy yields an optimal primal--dual pair.
\item $v^*>0$ if and only if the Dantzig system is infeasible. In this case,
\[
v^*=\frac{w^*}{M+1+w^*}.
\]
Every row equilibrium strategy $(q,r,s)$ has $r=0$, $s=v^*$, and $q$ is a
Farkas certificate. The map $(q,0,v^*)\mapsto(q/(1-v^*),0,0)$
is a bijection onto the optima of $D_M$.
\end{enumerate}
\end{theorem}
\begin{proof}
\noindent\textit{(i)}
The row player can guarantee zero by playing an equilibrium 
strategy of the
upper skew-symmetric block and assigning zero probability to the last row.

\medskip
\noindent\textit{(ii)}
A column strategy guarantees zero precisely when
$Cp\le dt$, $d\supt p\le0$, and $\one\supt p\le Mt$.
The last inequality and normalization give $t\ge1/(M+1)>0$.
Division by $t$ gives the constraints of $P_M$ at $w=0$, which
are also those of $\widetilde P_M$ at zero. Conversely, any such
$(z,0)$ gives the column strategy $(p,t)=(z,1)/(1+\one\supt z)$.
The claim follows from (i) and Theorem~\ref{thm:BR}(ii).

\medskip
\noindent\textit{(iii)}
By (i) and (ii), infeasibility is equivalent to $v^*>0$.
For a row strategy that guarantees $\delta>0$, the payoff inequalities are
\[
 C\supt q+dr+(s-\delta)\one\ge0,\qquad -d\supt q-Ms\ge\delta .
\]
The second inequality gives $d\supt q<0$. Since $q\ge0$, it follows
that $\one\supt q>0$, so normalization gives $s<1$. Multiplying the
first inequality by $q\supt$ and using skew-symmetry gives
\[
(s-\delta)\one\supt q\ge -r\,d\supt q\ge0.
\]
Thus $\delta\le s<1$, and we can set
\[
(u,\lambda,\rho)=\frac{(q,r,s-\delta)}{1-\delta}.
\]
The first inequality and strategy normalization give the constraints of
$\widetilde D_M$, and the second inequality becomes
\[
\frac{(M+1)\delta}{1-\delta}\le -d\supt u-M\rho .
\]
Conversely, a feasible $(u,\lambda,\rho)$ satisfying this bound gives
the row strategy $((1-\delta)u,(1-\delta)\lambda,\delta+(1-\delta)\rho)$.

By Theorem~\ref{thm:BR}(iii), every optimum of $D_M$ has the form
$(u,0,0)$ with $-d\supt u=w^*$. This triple is feasible for
$\widetilde D_M$, and $(\bar z,w^*)$ is feasible for $\widetilde P_M$.
Their objectives agree, so both are optimal. Pairing $(\bar z,w^*)$
with any optimum of $\widetilde D_M$ now gives
\[
\rho(M+w^*-\one\supt\bar z)=0.
\]
The slack is positive by \eqref{eq:strict-M}, hence $\rho=0$.
The two duals agree at $\rho=0$, so their optimal sets coincide.
A row equilibrium strategy
maps to a feasible point of $\widetilde D_M$ with
objective at least $(M+1)v^*/(1-v^*)$, so this quantity is at most $w^*$.
Conversely, a dual optimum of value $w^*$ maps to a row strategy
that guarantees $w^*/(M+1+w^*)$, so $v^*\ge w^*/(M+1+w^*)$.
Together the two inequalities give $(M+1)v^*/(1-v^*)=w^*$.
At equality the substitution gives $r=0$, $s=v^*$ and $q=(1-v^*)u$,
which proves the certificate and the bijection.
\end{proof}

\begin{remark}
At positive value, $s=v^*>0$, so the last row is tight against
every column equilibrium strategy $(p^*,t^*)$:
\begin{equation}\label{eq:FM-CS-s}
\one\supt p^*-Mt^*=v^*.
\end{equation}
Normalization gives $t^*=(1-v^*)/(M+1)$, hence $v^*/t^*=w^*$.
Dividing the column payoff bounds by $t^*$ shows that
$(p^*/t^*,v^*/t^*)$ is feasible for
$\widetilde P_M$ and attains $w^*$. By \eqref{eq:FM-CS-s} it lies
on the face $\one\supt z-w=M$. The optimum
in \eqref{eq:strict-M} has strict slack there, so this is a proper
face of the modified primal optimal set. In fact,
$\one\supt(p^*/t^*)=M+w^*>M$, so $p^*/t^*$ lies outside $P_M$.
\end{remark}

\section{Strict complementarity in Dantzig's game}\label{sec:zero-game}

Dantzig's skew-symmetric game has value zero. Its payoff matrix and
the inequalities that characterize its column equilibrium strategies $(p,t)$ are
\[
K=\begin{pmatrix} C&-d\\ d\supt&0\end{pmatrix},\qquad
Cp\le dt,\quad d\supt p\le0,\quad p,t\ge0,\quad \one\supt p+t=1 .
\]
The probability $t$ and the slack $-d\supt p$ of the last row are
complementary, since
\[
0=p\supt Cp\le t\,d\supt p\le0.
\]
When $t>0$, division by $t$ gives a solution of the Dantzig system.
When $-d\supt p>0$, we have $t=0$ and $C\supt p=-Cp\ge0$, so $p$
is a Farkas certificate. These tests leave open the case \(t=-d^\top p=0\). To exclude it, we add one row that requires the sum of
this complementary pair to be at least a positive constant. 
Section~\ref{sec:cook} instead uses an unresolved equilibrium to reduce the 
dimension of the LP pair.

\noindent\textbf{Assumption on $M$ for $G_M$.}
If the Dantzig system is feasible, there is a solution $z$ with
$\one\supt z\le M$. If it is infeasible, there is a Farkas certificate
$u$ with $d\supt u=-1$ and $\one\supt u\le M$.
Such a bound exists in the latter case because feasibility of
$Cz\le d$, $z\ge0$ would give joint primal--dual feasibility and hence
an optimal pair by LP duality. Farkas' lemma therefore gives a certificate,
which can be scaled to satisfy $d\supt u=-1$.

With $\eta=1/(M+1)$, the modified payoff matrix is
\begin{equation}\label{eq:zero-game}
G_M=\begin{pmatrix}
C&-d\\ d\supt&0\\ d\supt+\eta\one\supt & -\eta M
\end{pmatrix}.
\end{equation}
Against $(p,t)$ the added row pays $d\supt p+\eta-t$, since
$\one\supt p+t=1$. Thus a column strategy guarantees payoff at most zero
exactly when it is a Dantzig equilibrium strategy satisfying
\begin{equation}\label{eq:zero-column}
t-d\supt p\ge\eta .
\end{equation}

\begin{theorem}\label{thm:zero-game}
Under the preceding assumption on $M$, 
let $(p,t)$ be any column equilibrium strategy of $G_M$.
\begin{enumerate}[label=(\roman*)]
\item The value of $G_M$ is zero.
\item If $t>0$, the two blocks of $p/t$ give optimal solutions of
$(D)$ and $(P)$, respectively.
\item If $t=0$, then $p$ is a Farkas certificate that identifies an
infeasible member of the LP pair.
\end{enumerate}
\end{theorem}
\begin{proof}
\noindent\textit{(i)}
The row player can use an optimal strategy of $K$ and assign zero
probability to the added row, so the value of $G_M$ is at least zero.
To prove the reverse inequality it suffices to exhibit one column
equilibrium strategy of $K$ that satisfies \eqref{eq:zero-column}.
In the feasible case there is a solution $z$ with $\one\supt z\le M$.
Its normalization $(p,t)=(z,1)/(1+\one\supt z)$ satisfies $Cp\le dt$, 
$d\supt p=0$, and $t\ge\eta$.
In the infeasible case there is a certificate $u$ with $d\supt u=-1$
and $\one\supt u\le M$. For $(p,t)=(u/(\one\supt u),0)$, $Cp\le0$ and $-d\supt p=1/(\one\supt u)\ge1/M>\eta$.
In either case the column player guarantees at most zero.
Consequently, the column equilibrium strategies of $G_M$ are precisely those
of $K$ that satisfy \eqref{eq:zero-column}.

\smallskip
\noindent\textit{(ii)}
Since $t>0$, complementarity gives $d\supt p=0$. Dividing $Cp\le dt$
by $t$ shows that $p/t$ solves the Dantzig system. The conclusion follows
from Theorem~\ref{thm:dantzig-resolution}(i).

\smallskip
\noindent\textit{(iii)}
At $t=0$, the Dantzig inequalities give $C\supt p=-Cp\ge0$, and
the added row gives $-d\supt p\ge\eta>0$.
The conclusion follows from Theorem~\ref{thm:dantzig-resolution}(ii).
\end{proof}

\begin{remark}[Complete strict complementarity]\label{rem:complete-sc}
The construction extends to all $m+n+1$ complementary pairs of
Dantzig's game. For $M$ sufficiently large and $\eta=1/(M+1)$, the extended payoff matrix is
\[
\widehat G_M=\begin{pmatrix}K\\ K-I+\one\eta\one\supt\end{pmatrix}.
\]
The last row is the row added in $G_M$. For a column strategy
$a=(p,t)$, the lower block has nonpositive payoffs precisely when
$a-Ka\ge\one\eta$. By Tucker's theorem for skew-symmetric matrices
\cite[Theorem~7]{Tucker1956} (see also \cite{vonStengel2024}), there is a strategy $a$ with $Ka\le0$ and
$a-Ka>0$ componentwise. For sufficiently large $M$, this strategy satisfies $a-Ka\ge\one\eta$. It guarantees payoff at most zero,
and the row player can guarantee zero using the block $K$.
Hence every column equilibrium strategy satisfies both inequalities.
Since $a\supt(-Ka)=0$, exactly one of $a_i$ and $-(Ka)_i$
is positive for each $i$. When both LPs are feasible, Theorem~\ref{thm:zero-game}(iii)
rules out $t=0$, so $t>0$. Writing $(y,x)=p/t$, the first $m+n$
complementary pairs give
\[
y_i+(b-Ax)_i>0 \quad\text{for every }i,\qquad
x_j+(A\supt y-c)_j>0 \quad\text{for every }j.
\]
Thus every column equilibrium strategy yields a strictly
complementary optimal pair.

If the Dantzig system is infeasible, then $t=0$ and $p$ is a
Farkas certificate whose support contains the support of every
Farkas certificate for the system. Indeed, for any such certificate
$q$, skew-symmetry gives $0\le q\supt(-Cp)=p\supt Cq\le0$.
Hence $q_i>0$ implies $(Cp)_i=0$, and strict complementarity
then gives $p_i>0$.
\end{remark}

\section{Bijections between the equilibrium sets}\label{sec:relation}

Throughout this section the same $M$ satisfies the assumptions for
$E_M$, $F_M$, and $G_M$. Section~\ref{sec:direct} gives such
a choice for rational data.

\noindent\textit{(i) Feasible Dantzig system.}
By Theorems~\ref{thm:BR}(ii) and~\ref{thm:vScorrect}(ii), the column
equilibrium strategies of $E_M$ and $F_M$ parametrize the same Phase~I optima
$(z,0)$ through $z=Mh=p/t$. The resulting bijection and its inverse are
\[
(h,\sigma)\longmapsto
\frac{(Mh,1)}{1+M\one\supt h},
\qquad
(p,t)\longmapsto
\left(\frac{p}{Mt},\,1-\frac{\one\supt p}{Mt}\right).
\]
The column equilibrium strategies of $G_M$ all have $t>0$ by
Theorem~\ref{thm:zero-game}(iii), since a Farkas certificate would
contradict feasibility. Those of $F_M$ have $t>0$ by
Theorem~\ref{thm:vScorrect}(ii). On Dantzig equilibrium strategies with $t>0$,
complementarity gives $d\supt p=0$, so the added rows impose equivalent
conditions:
\[
t-d\supt p\ge\eta
\quad\Longleftrightarrow\quad t\ge 1/(M+1)
\quad\Longleftrightarrow\quad \one\supt p\le Mt .
\]
Thus $F_M$ and $G_M$ have the same column equilibrium strategies, and the displayed
maps also give the $E_M$--$G_M$ bijection and its inverse. Their denominators are positive throughout,
so they preserve faces and their incidences.

\medskip
\noindent\textit{(ii) Infeasible Dantzig system.}
By Theorems~\ref{thm:BR}(iii) and~\ref{thm:vScorrect}(iii), the
row equilibrium strategies of $E_M$ and $F_M$ parametrize the same dual optima
$(u,0,0)$ through $u=q/(1-v^*)$. The affine bijection and its inverse are
\[
 (u,0)\longmapsto ((1-v^*)u,0,v^*),\qquad
 (q,0,v^*)\longmapsto \left(q/(1-v^*),0\right).
\]

The corresponding bijection for $G_M$ sends the Brooks--Reny
\emph{row} equilibrium strategy
$(u,0)$ to the $G_M$ \emph{column} equilibrium strategy
$(u,0)$. Its image is the face
\[
\{(p,0)\text{ a column equilibrium strategy of }G_M:\ -d\supt p=w^*\}.
\]
Indeed, Theorem~\ref{thm:zero-game} and \eqref{eq:zero-column}
identify all $G_M$ column equilibrium strategies with triples $(p,0,0)$ feasible
for $D_M$ with objective at least $\eta$. Since this set is nonempty,
$w^*\ge\eta$. Thus it contains every dual optimum, and equality
$-d\supt p=w^*$ picks out precisely the maximizing face.
The inverse to Brooks--Reny is the identity on these coordinates.
The map from this face to von Stengel is $(p,0)\mapsto
((1-v^*)p,0,v^*)$, with inverse $(q,0,v^*)\mapsto(q/(1-v^*),0)$.
These affine bijections identify the face lattices and vertex-edge
graphs of both row-equilibrium polytopes with those of the indicated
face of $G_M$.

The face can be proper. For $A=(0)$, $b=-1$, and $c=0$, the
$G_M$ column equilibrium strategies form the segment $t=0$, $p_1+p_2=1$,
$p_1\ge\eta$, whereas the two row-equilibrium sets correspond to
its endpoint $p_1=1$.

\section{Computational requirements and reductions}\label{sec:computational}

\subsection{Computational framework}\label{sec:framework}

Adler \cite{Adler2013} required reductions from linear programming to
zero-sum games to be strongly polynomial, since no strongly polynomial
algorithm was then known for general linear programming. The recent
claim of such an algorithm \cite{OpenAI2026} motivates an additional
requirement for rational data. We require the construction of the game
and the recovery of an LP solution or certificate to be in
logspace-uniform NC (Nick's Class), a standard class of efficiently
parallelizable computations. For recovery, the input includes the
rational equilibrium returned by the game oracle.

Rational LP feasibility is P-complete \cite{DobkinLiptonReiss1979,Khachiyan1979}.
Hence, unless $\mathrm{NC}=\mathrm{P}$, no NC computation can resolve
every rational LP pair without the oracle. All three single-game
reductions satisfy the NC requirement. The explicit bound $M$ can
be computed in NC by standard parallel arithmetic \cite{HesseEtAl2002}.
Once $M$ is known, the payoff entries can be formed in parallel, and
recovery requires only a zero test and a rescaling of selected
equilibrium coordinates.

For the Cook reduction over an arbitrary ordered field, we count the
adaptive game calls separately from the field operations and order
comparisons used between calls and during recovery.

\subsection{Single-game reductions for rational data}\label{sec:direct}

For a single-game reduction the oracle supplies the value and an
equilibrium strategy for each player. For $E_M$ and $F_M$ the value
selects the column strategy in the feasible case and the row strategy
in the infeasible case. For $G_M$ the column strategy alone suffices.

Write each rational input coefficient as $p/q$ with $q>0$. Let
$\alpha=\max\{1,\max |p|\}$ and $\beta=\max q$, taken over $A,b,c$.
With these numerator and denominator bounds, von Stengel's explicit
choice of $M$ \cite[Theorem~7(c), equation~(55)]{vonStengel2024}
suffices for all three games.
Here $\ell=m+n+1$. The Phase-I program without its size
constraint (with $w\ge0$), the Dantzig system, and the certificate
system normalized by $d\supt u=-1$ each have at most $\ell$ equations
in standard form. Their entries, including right-hand sides, are signed
input coefficients, zeros, or units. Von Stengel's basic-solution
estimate therefore bounds the coordinate sum of every basic feasible
solution by $M-1$.\footnote{For a direct bound, clear denominators
row by row, including the right-hand side. Each row of these systems
has at most $\ell$ input coefficients, so the integer entries have
magnitude at most $\alpha\beta^\ell$. In Cramer's rule a nonzero
integer denominator has magnitude at least one, and each numerator
has magnitude at most $\ell!(\alpha\beta^\ell)^\ell$. At most $\ell$
basic coordinates are nonzero. Thus $1+\ell\,\ell!(\alpha\beta^\ell)^\ell$
also suffices as a common $M$.} It is well known that a linear program with a
nonempty pointed polyhedral feasible set and a finite optimal value
has an optimal basic feasible solution. For the standard-form
statement, see von Stengel \cite[Lemma~2(c)]{vonStengel2024}.
Taking a basic optimum in Phase~I gives
\eqref{eq:strict-M}; taking a basic solution of the applicable system
in Section~5 gives the required solution or certificate.

With rational coefficients given as numerator--denominator pairs,
this $M$ has polynomial bit length and can be computed using a number
of arithmetic operations bounded by a polynomial in $m$ and $n$. Forming each game and
recovering the LP answer from an exact equilibrium therefore give
a strongly polynomial reduction with one game oracle call.

For the complete strict-complementarity variant, the same estimate
with dimension $2\ell$ applies to
$a\ge0$, $Ka\le0$, $(I-K)a\ge\one$, using the coefficients of this
system. Tucker's theorem \cite[Theorem~7]{Tucker1956} and scaling give feasibility. Normalizing a
basic solution by its coordinate sum gives the margin required in
Section~5.

For algebraic input, the corresponding basis estimates use bounds
on nonzero determinants in the algebraic input model of Adler and
Beling \cite{AdlerBeling1994}, which accounts for the degree of the
field containing the data. All three single-game reductions require $M$ when
the game is formed. For arbitrary real data a sufficient $M$ exists
for each instance, but we know of no strongly polynomial procedure
for obtaining such a bound \emph{a priori} from the coefficients
without first resolving the LP pair.

\subsection{A Cook reduction using Dantzig's game}\label{sec:cook}

We give a simplified version of Adler's Cook reduction
\cite[Subsection~3.2]{Adler2013}. Adler formulated the reduction for
a system of linear equations in nonnegative variables. We apply his
elimination argument directly to the primal--dual LP pair. At each
stage we use Dantzig's original game for the current pair. If the
equilibrium leaves the pair unresolved, its homogeneous directions
identify all the complementary pairs to eliminate at that stage and
give the shifts that lift a solution or certificate back to the
preceding pair. The construction requires no $M$ and applies over
any ordered field. Each field operation and order comparison has unit
cost.

\begin{theorem}
An LP pair with $m$ inequalities and $n$ variables can be resolved with
at most $m+n$ calls to Dantzig games. The total number of additional
field operations and order comparisons is bounded by a polynomial
in $m$ and $n$. Each oracle call may return any column equilibrium
of the current Dantzig game.
Each stage either resolves the current LP pair or constructs a smaller
pair and a lift taking any resolution of that pair back to the current
one. The reduction applies over every ordered field.
\end{theorem}
\begin{proof}
Query $K$ and let $(p,t)$ be any column equilibrium. If $t>0$, return
$p/t$. If $d\supt p<0$, return the certificate $p$, as in Section~5.
Otherwise $t=d\supt p=0$. Write $p=(k,h)$. Then
\[
 k,h\ge0,\qquad A\supt k\ge0,\qquad Ah\le0,\qquad
 b\supt k=c\supt h,\qquad (k,h)\ne0.
\]
A positive common value makes $h$ a certificate of dual infeasibility;
a negative one makes $k$ a certificate of primal infeasibility.
It remains to consider $b\supt k=c\supt h=0$.

\smallskip
\noindent\emph{Reduce the entire support.}
Write the primal in slack form $BX=b$, $X\ge0$ with
$B=[\,A\ I\,]$, $X=(x,b-Ax)$ and cost $f=(c,0)$. The complementary
dual coordinates are $Y=B\supt y-f=(A\supt y-c,y)$. The oracle gives
two nonnegative directions in these coordinates:
\[
 H=(h,-Ah),\qquad R=B\supt k=(A\supt k,k).
\]
Their supports $I$ and $J$ are disjoint, since $BH=0$ implies
$H\supt R=0$. Free all $X_i$ for $i\in I$ and fix all $X_j=0$ for
$j\in J$. Dually, this fixes $Y_I=0$ and frees $Y_J$. Only the
indices $T=(I\cup J)^c$ retain a nonnegative complementary pair.

\smallskip
\noindent\emph{Lift a resolution.}
For any feasible pair of this modified problem, recover the original
signs by the shifts $X\gets X+\theta H$ and $y\gets y+\phi k$, where
\[
 \theta=\max\bigl(\{0\}\cup\{-X_i/H_i:i\in I\}\bigr),\quad
 \phi=\max\bigl(\{0\}\cup\{-Y_j/R_j:j\in J\}\bigr).
\]
Indeed the second shift adds $\phi R$ to $Y$. Each shift restores all
missing signs on its side while preserving the equations and the
objective, since $f\supt H=b\supt k=0$. Hence an optimal pair lifts to
an optimal pair. The same formulas lift either certificate: for a
primal improving direction use the first shift with $BX=0$ and
$f\supt X>0$; for a primal infeasibility multiplier use the second
with $Y=B\supt y$ and $b\supt y<0$.

\smallskip
\noindent\emph{Form the smaller Dantzig game.}
Here are the substitutions explicitly. Set $X_J=0$, take the rows of
$L$ to be a basis of the left nullspace of $B_I$, and solve
$B_I\supt y_0=f_I$. If this last equation is inconsistent, elimination
gives $g$ supported on $I$ with $Bg=0$ and $f\supt g>0$ (choose its
sign). The first shift makes $g$ a certificate of dual infeasibility.
Otherwise the remaining primal is
\[
 \max\ (f_T-B_T\supt y_0)\supt X_T
 \quad\text{subject to}\quad LB_TX_T=Lb,\qquad X_T\ge0,
\]
with objective constant $b\supt y_0$ suppressed.
Indeed, $B_IX_I=b-B_TX_T$ is solvable exactly when the displayed
equations hold. Back-substitution recovers $X_I$; a multiplier $v$
for the displayed equations gives $y=y_0+L\supt v$.
For homogeneous certificates use the same substitutions with $b=0$
for a direction or $y_0=0$ for a multiplier.

If row reduction yields $0=\beta$ with $\beta\ne0$, the corresponding
row combination, with its sign chosen appropriately, gives a multiplier
$v$ satisfying $v\supt LB_T=0$ and $v\supt Lb<0$. Set $y=L\supt v$
and apply the preceding shift $y\gets y+\phi k$. This gives
$B\supt y\ge0$ while preserving $b\supt y<0$, so $y$ certifies
primal infeasibility. Otherwise discard dependent rows. If the rank is $r$, express
$r$ basic coordinates in terms of the remaining $|T|-r$ coordinates
using any nonsingular basis. Nonnegativity of the basic coordinates
gives $r$ inequalities. Save the substitutions, the index sets, and the
directions $H,k$ for this stage. The reduced LP is now in the original
form, so the next query uses its Dantzig game. Inverting this dictionary substitution restores the
basic primal coordinates and the equality multipliers (the multipliers
of the $r$ inequalities are the basic dual slacks). The same inversion
with zero right-hand side or zero costs restores directions or
multipliers. Thus ordinary back-substitution followed by the two
shifts lifts every resolution.

The new game has order $|T|+1$. Since $(k,h)\ne0$, each unresolved
call removes at least one complementary pair, and in fact removes
$|I|+|J|$ pairs. A problem with no rows or no columns is resolved
by inspecting the signs of its costs or right-hand sides. This proves the call bound.

\smallskip
\noindent\emph{Recover the original resolution.}
Once a stage resolves its LP pair, apply the saved lifts in reverse
order, starting with the most recent reduction. At each step,
back-substitute and apply both shifts to an optimal pair, the primal
shift alone to an improving direction, or the dual shift alone to an
infeasibility multiplier. The result resolves the preceding pair.
After the first stage's lift, it therefore resolves the original pair.
Each reduction and each lift uses a number of field operations and
order comparisons bounded by a polynomial in $m$ and $n$.
There are at most $m+n$ stages and at most one lift per stage.
Recovery requires no further game calls.

Finally, the game oracle can take its values and strategies in the
given ordered field by finite-game minimax over that field
\cite{Gale1960}. The deletion, pivot, and lifting formulas use only
field arithmetic and order, so the same proof and operation count apply.
\end{proof}

\enlargethispage{2\baselineskip}
\subsection*{Acknowledgments}
\setlength{\itemsep}{0pt}
\setlength{\parskip}{0pt}

During the preparation of this work, the authors used  GPT-6.2 Astra and 
Claude Opus 5.5 to improve language clarity and readability, 
as well as to assist in checking the mathematical derivations. 
After using these tools, the authors independently verified all calculations, 
reviewed and edited the content as needed, and take full
responsibility for the final publication.

\end{document}